\documentclass[12pt,reqno]{amsart}
\usepackage{amsmath, amssymb, amsthm, amsfonts} 
\usepackage{url}
\usepackage{mathtools}
\usepackage[breaklinks]{hyperref}
\usepackage{tikz}
\usetikzlibrary{decorations.markings}
\usepackage{array}
\renewcommand{\(}{\left\(}
\renewcommand{\)}{\right\)}
\renewcommand{\[}{\left\[}
\renewcommand{\]}{\right\]}

\usepackage{subcaption}

\newtheorem{thm}{Theorem}[section]
\newtheorem{lem}[thm]{Lemma}
\newtheorem{prop}[thm]{Proposition}
\theoremstyle{definition}

\newcommand{\Mod}[1]{\ (\mathrm{mod}\ #1)}

\newtheorem{conjecture}[thm]{Conjecture}
\newtheorem{defn}[thm]{Definition}

\numberwithin{equation}{section}
 \theoremstyle{plain}

\begin{document}
\title[Ono-type congruences for $r$-colored partition function]{Ono-type congruences for $r$-colored partition function} 

\author{Bittu Chahal}
\address{Bittu Chahal\\ Department of Mathematics \\
Indian Institute of Technology Indore \\
Indore, Simrol, Madhya Pradesh 453552, India.} 
\email{bittuchahal2397@gmail.com, bittu@iiti.ac.in}

\author{Bibekananda Maji}
\address{Bibekananda Maji\\ Department of Mathematics \\
Indian Institute of Technology Indore \\
Indore, Simrol, Madhya Pradesh 453552, India.} 
\email{bibek10iitb@gmail.com, bmaji@iiti.ac.in}

\author{Arya Patel}
\address{Arya Patel\\ Department of Mathematics \\
Indian Institute of Technology Indore \\
Indore, Simrol, Madhya Pradesh 453552, India.} 
 \email{phd2401241001@iiti.ac.in}

\thanks{2020 \textit{Mathematics Subject Classification.} Primary 11P83; Secondary 11F33, 11F37.\\
\textit{Keywords and phrases.} Partition function, $r$-colored partition function,  Ono-type congruences,  Newman's conjecture.}

\begin{abstract}
Ramanujan discovered three simple congruences for the partition function modulo $5, 7$ and $11$.  He further conjectured that there are no further simple congruences which was later confirmed by Ahlgren and Boylan. However, Ono in his seminal paper proved that there are infinitely many non-trivial congruences  of the form 
$p(An+B)\equiv 0\pmod{\ell }$,  for every prime $ \ell \geq 5$,  where $A$ and $ B$ are some suitable  integers. 
In this paper,  we study Ono-type congruences and a generalization of Newman's conjecture for the $r$-colored partition function.

\end{abstract}

\maketitle

\section{{\bf Introduction}}


In $1919$, Ramanujan \cite{Ramanujan2} established the following three celebrated congruences for the partition function $p(n)$,  for every non-negative integer $n$,
\begin{align*}
		p(5n+4) &\equiv 0 \pmod{5},\\
		p(7n+5) &\equiv 0 \pmod{7},  \\
		p(11n+6) &\equiv 0 \pmod{11}.
	\end{align*}
    
Furthermore, he \cite{Ramanujan} conjectured that ``...there are no equally simple properties for any moduli involving primes other than $5,7$, and $11$.'' Nearly eight decades later in 2003, Ahlgren and Boylan \cite{Ahlgren} confirmed Ramanujan's conjecture. 
For a prime $\ell$, we say that a congruence of the form
\begin{align*}
 p(\ell n+a)\equiv 0\pmod{\ell},
 \end{align*}
for some $0 \leq a \leq \ell -1$ and  all non-negative integers $n$, is a Ramanujan-type congruence modulo $\ell$.
Ramanujan's fundamental works \cite{Ramanujan2, Ramanujan, Ramanujan1}  on partition congruences laid the foundation for further research on the congruence properties of the partition function $p(n)$ (see \cite{MR1802511, Ahlgren, Ono}).  Ramanujan's congruences gave birth to new combinatorial statistics like rank and crank,  for more details on these concepts we refer the reader to \cite{AG, ASD, Dyson, GKS}.  Since then, congruences of the form $p(An+B) \equiv 0 \Mod{m}$
have been extensively studied, although finding new congruences of this type remains a challenging problem. Atkin \cite[p. 565]{MR227105} obtained congruences such as
\begin{align*}
  p(11^3 \cdot 13n + 237) \equiv 0 \pmod{13}.  
\end{align*}

In his groundbreaking work, Ono \cite{Ono} investigated the distribution of $p(n)$ and proved that if $m\geq 5$ is prime, then there are in fact infinitely many congruences of the above type. More precisely, he established the following result.
\begin{thm}\cite[Theorem 1]{Ono}
		Let $m \geq 5$ be prime and $k$ a positive integer. A positive proportion of the primes $\ell$ satisfy
		\begin{align}
			p\left(\frac{m^k \ell^3 n + 1}{24}\right) \equiv 0 \pmod{m}\label{Ono}
		\end{align}
		for every non-negative integer $n$ coprime to $\ell$.
	\end{thm}
In particular, when $m=13$, Ono obtained the following congruence of Atkin and O'Brien \cite[p. 445]{MR214540} that for every nonnegative integer $n$
\begin{align*}
   p(59^4\cdot 13n+111247)\equiv 0 \pmod{13}. 
\end{align*}

It is natural to ask whether the values of the partition function $p(n)$ are equidistributed among the residue classes modulo $m$. In this direction, Newman \cite{MR115981} proposed the following conjecture.
\begin{conjecture}[Newman]
    If $m$ is an integer, then for every residue class $v \Mod{m}$ there are infinitely many non-negative integers $n$ for which $p(n) \equiv v \Mod{m}$.
\end{conjecture}
\sloppy Atkin, Newman and Kolberg \cite{MR227105, MR252324, MR117213, MR115981} proved the conjecture for $m=2, 5, 7, 13, 17, 19, 29$, and $31$, whereas Ono \cite{Ono} proved it for any good prime $m\geq 5$. 

\begin{defn}
	Let $m$ be an integer coprime to $6$.	We say $m$ is ``good'' if for every $v \Mod{m}$ there is a non-negative integer $n_v$ such that $mn_v \equiv -1 \Mod{24}$ and
		\begin{align*}
			p\left(\frac{mn_v + 1}{24}\right) \equiv v \pmod{m}.
		\end{align*}
	\end{defn}
    Subsequently, Ahlgren \cite{MR1802511} proved the conjecture for all good positive integers coprime to $6$. Later, Ahlgren and Boylan \cite{Ahlgren} settled the conjecture for every prime $m$ with the possible exception of $m=3$.

It is of independent interest to study the distribution of $r$-colored partition function.
An $r$-colored partition of $n$ is a partition of $n$ in which each part is assigned one of a fixed set of $r$ colors. Let $p_r(n)$ denote the number of $r$-colored partitions of positive integer $n$. As usual, we adopt the convention that $p_r(0)=1$ and $p_r(n)=0$ if $n\notin\mathbb{Z}_{\geq 0}$. Several mathematicians \cite{MR233777, MR706138, Newmann2, Newmann1} studied the distribution of the $r$-colored partition function modulo prime powers. Kiming and Olsson \cite{KL} investigated Ramanujan-type congruences for the $r$-colored partition function by establishing necessary criteria for the existence of such congruences. Building on their work, Boylan \cite{Boylan} classified the complete set of exceptional primes for the Ramanujan-type congruences of the $r$-colored partition function.

Treneer \cite{Treneer} established congruence relations for the Fourier coefficients of weakly holomorphic modular forms modulo powers of primes, using the theory of modular forms and Hecke operators, which consequently yield congruences for the $r$-colored partition function. Dicks \cite{Robert} established infinitely many congruences for the $r$-colored partition function of the form $p_r(\ell Q^3n+\beta)\equiv0\pmod{\ell}$ for a broad class of odd $r$, using modular Galois representations. More recently, Beckwith et al. \cite{BCCDGS} studied theta-type congruences of the form $p_r(\ell mn+t)\equiv0\pmod{\ell}$ and identified broad families of $(r,\ell)$ for which such congruences hold. More details on congruences for the $r$-colored partition function can be found in \cite{BS,CDH,DLZ,HL,Huber,Tang}.

%

In this article, we establish an infinite family of Ono-type congruences for the $r$-colored partition function. We refer to the congruences like \eqref{Ono} as Ono-type congruences. Furthermore, we study the Newman conjecture for $p_r(n)$, motivated by the work of Ono \cite{Ono} and Ahlgren and Boylan \cite{Ahlgren} for $p(n)$.
\section{Main results}
In this section, we state our main results.
\begin{thm}\label{main-r}
    Let $m \geq 5$ be prime and $k,r$ be positive integers such that $\left\lceil\frac{r(m^2-1)}{24m}\right\rceil > \frac{rm}{24}$. A positive proportion of the primes $\ell$ have the property that for every non-negative integer $n$ coprime to $\ell$,
		\begin{align}
			p_r\left(\frac{m^k \ell^3 n + r}{24}\right) \equiv 0 \pmod{m}, \label{p2 r odd}
		\end{align}
		if $r$ is odd and,
		\begin{align}
			p_r\left(\frac{m^k \ell n + r}{24}\right) \equiv 0 \pmod{m}, \label{p2 r even}
		\end{align}
		if $r$ is even.
\end{thm}

\begin{thm}\label{thm:r3k1}
For $k=1$, if the pair $(m,\ell)$ appears in the tables below corresponding to $r=1,3,5$, then the congruence in \eqref{p2 r odd} holds for every non-negative integer $n$ coprime to $\ell$. If $(m,\ell)$ appears in the tables corresponding to $r=2,4$, then the congruence in \eqref{p2 r even} holds for every non-negative integer $n$ coprime to $\ell$.
\begin{table}[h]
 \centering
\begin{subtable}[b]{.3\linewidth}
\centering
\begin{tabular}{c c }
\hline
$m$ & $\ell$ \\
\hline
$13$ & $59$ \\
$17$ & $41$ \\
$19$ & $101$ \\
$23$ & $5, 19, 37, 47$ \\
\hline
\end{tabular}
\caption{$r$=1}
\label{tab:example1}
\end{subtable}
\hfill
\begin{subtable}[b]{.3\linewidth}
\centering
\begin{tabular}{c c }
\hline
$m$ & $\ell$ \\
\hline
$5$ & $5, 19, 29, 59$ \\
$7$ & $7, 13, 41$ \\
$13$ & $11, 29, 31, 41$ \\
$19$ & $5, 29, 47$ \\
\hline
\end{tabular}
\caption{$r$=3}
\label{tab:example3}
\end{subtable}
\hfill
\begin{subtable}[b]{.3\linewidth}
\centering
\begin{tabular}{c c }
\hline
$m$ & $\ell$ \\
\hline
$7$ & $7, 17, 23, 41$ \\
$17$ & $11, 19, 41$ \\
$19$ & $37$ \\
\phantom{0} & \phantom{0} \\
\hline
\end{tabular}
\caption{$r$=5}
\label{tab:example5}
\end{subtable}
\end{table}
\begin{table}[h]
\centering
\begin{subtable}[b]{.45\linewidth}
\centering
\begin{tabular}{c c }
\hline
$m$ & $\ell$ \\
\hline
$7$ & $7,11,13,19,23,29,31,43,47,53,59$ \\
$11$ &$ 7,11,19,23,31,43,47,59$ \\
$13$ & $29$ \\
\hline
\end{tabular}
\caption{$r$=2}
\label{tab:example2}
\end{subtable}
\hfill
\begin{subtable}[b]{.45\linewidth}
\centering
\begin{tabular}{c c }
\hline
$m$ & $\ell$ \\
\hline
$5$ & $5,11,17,23,29,37,41,47,53,59$ \\
$11$ & $5,11,17,23,29,41,47,53,59$ \\
\phantom{0} & \phantom{0} \\
\hline
\end{tabular}
\caption{$r$=4}
\label{tab:example4}
\end{subtable}
\end{table}

\end{thm}
Note that the case $(k,r,m,\ell) = (1,1,13,59)$ appears in \cite[p.~304]{Ono}. As an example, for 
$(k, r, m, \ell)= (1, 3, 13, 11)$, 
we find that for every non-negative integer $n$
\begin{align*}
p_3(11^4\cdot13n+2163) \equiv 0 \pmod{13}.
\end{align*}
Similarly, for $(k, r, m, \ell)= (1, 3, 19, 5)$,  we have
\begin{align*}
	p_3(5^4 \cdot 19n + 297) \equiv 0 \pmod{19}.
\end{align*}
\begin{defn}[Good integer for $r$-color]
Let $m$ be an integer coprime to $6$.	We say $m$ is ``$r$-good'' if for every $v \Mod{m}$ there is a non-negative integer $n_v$ such that $mn_v \equiv -r \Mod{24}$ and
		\begin{align*}
			p_r\left(\frac{mn_v + r}{24}\right) \equiv v \pmod{m}.
		\end{align*}    
\end{defn}

\begin{thm}\label{thm:Newmann}
   Let $r$ be a positive integer. If $m\geq 5$ is a $r$-good prime then for every residue class $v\pmod{m}$ there are infinitely many non-negative integers $n$ for which $p_r(n)\equiv v\pmod{m}$. Moreover, for every residue class $v\pmod{m}$, we have
   \begin{align*}
       \#\{0\leq n\leq X : p_r(n)\equiv v\pmod{m} \}\gg_{m,r,v}\begin{cases}
 \sqrt{X}/\log X,  &\mbox{if }\ 1\leq v\leq m-1,\\
   X,  & \mbox{if}\ v=0.
\end{cases}
   \end{align*}   
\end{thm}
Using Mathematica, we checked that all primes $5\leq m \leq 59$ are $r$-good for $r=2,3,4,5$ except the pairs $(r,m) \in \{(2,5),(3,11),(3,17),(4,7),(5,11),(5,23)\}$. Motivated by the work of Boylan \cite{Boylan} and the above computation, we state the following conjecture.   
\begin{conjecture}
 For every $r$, there are only finitely many primes $m \geq 5$ which are not $r$-good.  
 \end{conjecture}
 For example,  we speculate that $5$ is the only non-$2$-good prime,  and $11$ and $17$ are the only non-$3$-good primes.

\section{Preliminaries}
This section is devoted to review and establish a few preliminary results that will be needed to prove our main theorems. We begin with some notations and definitions. Let $\lambda \in \frac{1}{2}\mathbb{Z}$ and $N$ be a positive integer such that $4 \ | \ N$ whenever $w \not\in \mathbb{Z}$. Denote by $S_\lambda(\Gamma_0(N), \chi)$ the space of cusp forms of weight $\lambda$ for the congruence subgroup $\Gamma_0(N)$ and with Nebentypus character $\chi$. For a prime $\ell$, we also denote by $S_\lambda(\Gamma_0(N), \chi)_\ell$ the $\mathbb{F}_\ell$-vector space of reductions modulo $\ell$ of the Fourier expansions of the forms in $S_\lambda(\Gamma_0(N), \chi)$ with integer coefficients.

The generating function of the $r$-colored partition function $p_r(n)$ is given by
\begin{align}
\sum_{n=0}^\infty p_r(n)q^n = \prod_{n=1}^\infty \frac{1}{(1-q^n)^r}. \label{pr-n defn} 
\end{align}
The Dedekind eta function $\eta(z)$ and the Ramanujan Delta function $\Delta(z)$  are defined as follows:
\begin{align*}
    \eta(z) &\coloneq q^{1/24} \prod_{n=1}^\infty (1-q^n) \quad \text{and} \quad \Delta(z) \coloneq \eta^{24}(z) = q \prod_{n=1}^\infty (1-q^n)^{24},
\end{align*}
where $z$ lies in the upper-half plane and $q \coloneq e^{2\pi iz}$.  $\Delta(z)$ is the unique normalized weight $12$ cusp form over the full modular group $SL_2(\mathbb{Z})$. We also recall the Eisenstein series $E_4(z)$ and $E_6(z)$ of weights $4$ and $6$, respectively,
\begin{align*}
    E_4(z) &\coloneqq 1 + 240 \sum_{n=1}^\infty \sigma_3(n) q^n\quad \text{and}\quad  
    E_6(z) \coloneqq 1 - 504 \sum_{n=1}^\infty \sigma_5(n) q^n,
\end{align*}
where $\sigma_k(n) \coloneqq \sum_{d | n} d^k$. We now define two operators $U$ and $V$ acting on formal power series. Let $M$ and $j$ be positive integers. Then
\begin{align*}
    \left(\sum_{n = 0}^\infty a(n) q^n\right) | \ U(M) &\coloneq \sum_{n = 0}^\infty a(Mn) q^n, \\
	\left(\sum_{n = 0}^\infty a(n) q^n\right) | \ V(j) &\coloneq \sum_{n = 0}^\infty a(n) q^{jn}.
\end{align*}
Let $f = \sum_{n=1}^\infty a_f(n) q^n \in S_{\lambda+\frac{1}2}(\Gamma_0(N_1), \chi_f)$ be a half-integral weight cusp form and $g = \sum_{n=1}^\infty a_g(n) q^n \in S_\mu(\Gamma_0(N_2), \chi_g)$ be an integral weight cusp form. Then for a prime $\ell$, the Hecke operators \cite{Serre-Stark} are defined as follows:
\begin{align}
    	f \ | \ T(\ell^2) &\coloneq \sum_{n=1}^{\infty} \bigg(a_f(\ell^2n) + \chi_f(\ell)\left(\frac{(-1)^\lambda n}{\ell}\right) \ell^{\lambda-1} a_f(n)  + \chi_f(\ell^2)\ell^{2\lambda-1} a_f(n/\ell^2) \bigg)  q^n \label{T-l2}
\end{align}
and
\begin{align}
g \ | \ T_\ell \coloneq \sum_{n=1}^{\infty} \left(a_g(n\ell) + \chi_g(\ell)\ell^{\mu-1} a_g(n/\ell)\right) q^n. \label{T-l} 
\end{align}
We next recall some essential facts concerning the Shimura correspondence (see \cite{Cipra, Niwa, Shimura} for more details). Let $\lambda\geq 2$ be an integer and $f(z) = \sum_{n=1}^{\infty} a_f(n)q^n \in S_{\lambda+\frac{1}{2}}(\Gamma_0(4N),\psi)$ be a cusp form. For a square-free positive integer $t$, define $A_t(n)$ by
\begin{align*}
    \sum_{n=1}^{\infty} \frac{A_t(n)}{n^s} \coloneq L(s-\lambda+1, \psi\chi_{-1}^\lambda\chi_t) \cdot \sum_{n=1}^{\infty} \frac{a_f(tn^2)}{n^s},
\end{align*}
where $L(s,\chi)$ is the Dirichlet $L$-function and $\chi_{-1}$ (resp. $\chi_t$) is the Kronecker character for $\mathbb{Q}(i)$ (resp. $\mathbb{Q}(\sqrt{t})$). The Shimura correspondence $S_t$ of $f(z)$ is defined by
\begin{align*}
    S_t(f(z)) \coloneq \sum_{n=1}^{\infty} A_t(n) q^n,
\end{align*}
which is a cusp form in $S_{2\lambda}(\Gamma_0(4N), \psi^2)$. Furthermore, the Shimura correspondence commutes with the Hecke operators in the following way, whenever $ \ell \nmid 4N$ is prime, then
\begin{align*}
    S_t(f \ | \ T(\ell^2)) = S_t(f) \ | \ T_\ell,
\end{align*}
where $T_\ell$ (resp. $T(\ell^2)$) are the Hecke operators defined above acting on $S_{2\lambda}(\Gamma_0(4N),\psi^2)$ (resp. $S_{\lambda+\frac{1}{2}}(\Gamma_0(4N), \psi)$).

For $m \geq 5$ a prime and $k$ a positive integer, we define $\delta(m,k) \coloneqq (m^{2k}-1)/24 \in \mathbb{Z}$.
We next state the following elementary result.
\begin{lem} \label{lem-rmk}
   Let $k$ be a positive integer. If for some positive integer $r$ and prime $m \geq 5$,
    \begin{align*}
        \left\lceil\frac{r\delta(m,k)}{m^k}\right\rceil > \frac{rm^k}{24}
    \end{align*}
    holds for $k = 1$, then it also holds for all $k > 1$.
\end{lem}
\begin{proof}
    Using the standard fact of the ceiling function that for real $x$ and $\epsilon >0$,  $\left\lceil x - \epsilon \right\rceil > x$ if and only if $\{x\} > \epsilon$, it suffices to establish the following inequality:
    \begin{align*}
        \left\{ \frac{rm^k}{24}\right\} > \frac{r}{24m^k}.
    \end{align*}
    Since $m^2 \equiv 1 \Mod{24}$ and $\frac{r}{24m^k}$ is a decreasing function of $k$, it suffices to show that
    \begin{align}
        \left\{ \frac{r}{24}\right\} > \frac{r}{24m^2}, \label{eq:rm1}
    \end{align}
    provided that
    \begin{align}
        \left\{ \frac{rm}{24}\right\} > \frac{r}{24m}. \label{eq:rm2}
    \end{align}
    Write $r = 24q + a$ and $am = 24s + b$, where $0 \leq a,b < 24$. This implies
    \begin{align}
        \left\{ \frac{r}{24}\right\} =  \frac{a}{24}\ \text{and}\ \left\{ \frac{rm}{24}\right\} = \frac{b}{24}. \label{eq:ra}
    \end{align}
    By \eqref{eq:rm2}, we have $bm > r$. Moreover, since $am \geq b$, it follows that $am^2 > r$. Dividing both sides by $24m^2$ and using \eqref{eq:ra}, we obtain \eqref{eq:rm1}. This completes the proof of Lemma \ref{lem-rmk}.
\end{proof}
Next, we state an important result of Serre \cite[(6.4), p.~19]{MR434996} which will be crucial to obtain infinitely many congruences for the $r$-colored partition function. 
 \begin{prop}[Serre] \label{thm:serre}
    The set of primes $\ell \equiv -1 \Mod{N}$ for which
    \begin{align*}
        f \ | \ T_\ell \equiv 0 \pmod{m}, \ \forall \ f(z) \in S_k(\Gamma_0(N), \nu)_m,
    \end{align*}
    has positive density. Here, $T_\ell$ denotes the usual Hecke operator of index $\ell$ acting on $S_k(\Gamma_0(N),\nu)$.
\end{prop}

For a prime $m \geq 5$ and a positive integer $k$, we define the generating function $F_r(m,k;z)$ and the sequence $a_r(m,k,n)$ by
\begin{align*}
    F_r(m,k;z) &\coloneq \sum_{\substack{n = 0 \\ m^k n \equiv -r \Mod{24}}}^\infty p_r\left(\frac{m^kn + r}{24}\right) q^n \pmod{m},
\end{align*}
and
\begin{align*}
    \sum_{n=0}^{\infty} a_r(m,k,n) q^n &\coloneq \frac{\left(\Delta^{r \delta(m,k)}(z) \ | \ U(m^k)\right) | \ V(24)}{\eta^{rm^k}(24z)} \pmod{m}.
\end{align*}
The following theorem establishes a relation between $F_r(m,k;z)$ and $a_r(m,k,n)$.
\begin{thm} \label{thm:r-F-to-a}
   Let $F_r(m,k;z)$ and $a_r(m,k,n)$ be as defined above. Suppose that $r$ and $m$ satisfy $\left\lceil\frac{r\delta(m,1)}{m}\right\rceil > \frac{rm}{24}$. Then we have
    \begin{align*}
        F_r(m,k;z) \equiv \sum_{n=0}^{\infty} a_r(m,k,n) q^n \pmod{m}.
    \end{align*}
\end{thm}
\begin{proof}
   Using the generating function \eqref{pr-n defn} of $p_r(n)$, we obtain 
    \begin{align}
		\frac{\eta^{rm^k}(m^kz)}{\eta^r(z)} \ | \ U(m^k) &= \left\{\,\,\sum_{n=0}^{\infty} p_r(n)q^{n+r\delta(m,k)} \cdot \prod_{n=1}^{\infty} (1-q^{m^kn})^{rm^k}\right\} \ | \ U(m^k) \nonumber \\
        &= \sum_{n = -\left\lfloor\frac{r\beta(m,k)}{m^k}\right\rfloor}^{\infty} p_r(m^kn + r\beta(m,k)) q^{n + \frac{r\delta(m,k) + r\beta(m,k)}{m^k}} \cdot \prod_{n=1}^{\infty} (1-q^n)^{rm^k}, \label{eq:r-eta}
	\end{align}
    where $1 \leq \beta(m,k) \leq m^k - 1$ satisfies $24\beta(m,k) \equiv 1 \Mod{m^k}$. Since $(1-X^{m^k})^{m^k} \equiv (1-X)^{m^{2k}} \Mod{m}$, it follows that
    \begin{align}
        \frac{\eta^{rm^k}(m^kz)}{\eta^r(z)} \equiv \Delta^{r\delta(m,k)}(z) \pmod{m}. \label{eq:eta-delta}
    \end{align}
   The above congruence with \eqref{eq:r-eta} yields
    \begin{align*}
        \sum_{n = -\left\lfloor\frac{r\beta(m,k)}{m^k}\right\rfloor}^{\infty} p_r(m^kn + r\beta(m,k)) q^{n + \frac{r\delta(m,k) + r\beta(m,k)}{m^k}} \equiv \frac{\Delta^{r\delta(m,k)}(z) \ | \ U(m^k)}{\prod_{n=1}^{\infty} (1-q^n)^{rm^k}} \pmod{m}.
    \end{align*}
    Replacing $q$ by $q^{24}$ and dividing by $q^{rm^k}$, we obtain
    \begin{align}
        \sum_{n = -\left\lfloor\frac{r\beta(m,k)}{m^k}\right\rfloor}^{\infty} p_r(m^kn + r\beta(m,k)) q^{24n + \frac{24r\beta(m,k)-r}{m^k}} \equiv \sum_{n=0}^{\infty} a_r(m,k,n)q^n \pmod{m}.  \label{eq: pr-ar}
    \end{align}
    Using the fact that
    \begin{align*}
        \Delta^{r\delta(m,k)}(z) = q^{r\delta(m,k)} - \cdots \ ,
    \end{align*}
   we see that the series on the right-hand side of \eqref{eq: pr-ar} begins with the index $24 \left\lceil\frac{r \delta(m,k)}{m^k}\right\rceil - rm^k$. On the other hand, the series on the left-hand side begins with the index $24\left\{\frac{r\beta(m,k)}{m^k}\right\} - \frac{r}{m^k}$. Observing that $\beta(m,k) \equiv -\delta(m,k) \Mod{m^k}$ and using the identity $x = \lceil x \rceil - \{-x\}$ for all real $x$, we deduce that both series begin at the same index. Moreover, Lemma \ref{lem-rmk} establishes that both series are power series with zero constant term. We now make a suitable change of variable to obtain
    \begin{align*}
        \sum_{n = -\left\lfloor\frac{r\beta(m,k)}{m^k}\right\rfloor}^{\infty} p_r(m^kn + r\beta(m,k)) q^{24n + \frac{24r\beta(m,k)-r}{m^k}} = \sum_{\substack{n = 0 \\ m^k n \equiv -r \Mod{24}}}^\infty p_r\left(\frac{m^k n + r}{24}\right) q^n,
    \end{align*}
    which, by \eqref{eq: pr-ar}, proves the theorem.
\end{proof}

As in \cite[Proposition 7]{Ono}, one can analogously show that the operator $U(m)$ generates an inductive sequence of the functions $F_r(m,k;z)$:
\begin{prop} \label{prop:r-F-jump}
    For $r,k$ positive integers and $m \geq 5$ prime satisfying $\left\lceil\frac{r\delta(m,1)}{m}\right\rceil > \frac{rm}{24}$, we have
    \begin{align*}
        F_r(m,k+1;z) \equiv F_r(m,k;z) \ | \ U(m) \pmod{m}.
    \end{align*}
\end{prop}

We next establish that the generating function $F_r(m,k;z)$ is a modular form.
\begin{thm} \label{thm:r-F-modform}
    If $m \geq 5$ is prime and $r$ is a positive integer such that $\left\lceil\frac{r\delta(m,1)}{m}\right\rceil > \frac{rm}{24}$, then for every positive integer $k$ we have
    \begin{align*}
        F_r(m,k;z) \in S_{\frac{r(m^2-m-1)}{2}}(\Gamma_0(576m),\chi^r \chi_{-1}^\alpha\chi_m^{k-1})_m,
    \end{align*}
    where $\chi = \left(\frac{12}{\cdot}\right)$ is the non-trivial quadratic character of conductor $12$ and $\chi_m$ is the Kronecker character for $\mathbb{Q}(\sqrt{m})$. Here, $\alpha = 1$ for $r \equiv 2 \Mod{4}$ and $\alpha = 0$ otherwise.
\end{thm}
\begin{proof}
 From \cite[Lemma 1]{SS}, one can see that $U(m)$ defines a map 
    \begin{align*}
        U(m) : \ S_{\lambda+\frac{1}{2}} (\Gamma_0(4Nm),\nu) \longrightarrow \ S_{\lambda + \frac{1}{2}} (\Gamma_0(4Nm), \nu\chi_m).
    \end{align*}
    By Proposition \ref{prop:r-F-jump} it suffices to prove that
    \begin{align*}
        F_r(m,1;z) \in S_{\frac{r(m^2-m-1)}{2}}(\Gamma_0(576m),\chi^r \chi_{-1}^\alpha)_m.
    \end{align*}
    Since $\Delta^{r\delta(m,1)}(z) \in  S_{12r\delta(m,1)}(\Gamma_0(1))$, using a well-known result on the basis of cusp forms of weight divisible by $4$, we can write
    \begin{align*}
        \Delta^{r\delta(m,1)}(z) \ | \ U(m) \equiv \sum_{j \geq 1} \alpha_j \Delta(z)^j E_4(z)^{3r\delta(m,1)-3j} \pmod{m},
    \end{align*}
    where $\alpha_j \in \mathbb{F}_m$. Using similar arguments as in the proof of Theorem \ref{thm:r-F-to-a}, we get that
    \begin{align*}
        \Delta^{r\delta(m,1)}(z) \ | \ U(m) = \sum_{n = n_0}^\infty t(n)q^n,
    \end{align*}
    where $n_0 \geq r\delta(m,1)/m$. By the imposed condition on $r$ and $m$, we find that
    \begin{align*}
        \frac{\left(\Delta^{r\delta(m,1)}(z) \ | \ U(m)\right) \ | \ V(24)}{\eta^{rm}(24z)} \pmod{m}
    \end{align*}
    is a cusp form. Since the numerator is a cusp form of weight $\frac{r(m^2-1)}{2}$ over $\Gamma_0(24)$ \cite[Proposition 2.22]{Ono1} and $\eta(24z)$ is a cusp form of weight $1/2$ over $\Gamma_0(576)$ with character $\chi$ \cite[Proposition 2.3]{Ono1}, the desired result follows immediately for odd $r$. For even $r$, the result follows after using \cite[Theorem 1.64]{Ono1}.
\end{proof}

\section{Proof of main results}
\begin{proof}[Proof of Theorem \ref{main-r}]
    The result is immediate if $F_r(m,k;z) \equiv 0 \pmod{m}$, so we may assume that $F_r(m,k;z) \not\equiv 0 \pmod{m}$.
    First, suppose that $r$ is odd. By Theorem \ref{thm:r-F-modform}, we have $F_r(m,k;z) \in  S_{\frac{r(m^2-m-1)}{2}}(\Gamma_0(576m),\chi\chi_m^{k-1})_m$, since $\chi^r = \chi$. Let $\mathfrak{P}(m)$ denote the set of primes $\ell \equiv -1 \Mod{576m}$ such that
    $ f \ | \ T_\ell \equiv 0 \Mod{m} $
    for every $f \in S_{r(m^2-m-1)-1}(\Gamma_0(576m), \chi_{0})_m$. Applying Proposition \ref{thm:serre}, we see that the set $\mathfrak{P}(m)$ contains a positive proportion of the primes. By the commutativity of the Shimura correspondence, if $\ell \in  \mathfrak{P}(m)$ and $t$ is a square-free positive integer, then
    \begin{align*}
        S_t(F_r(m,k;z)) \ | \ T(\ell^2) \equiv 0 \pmod{m}.
    \end{align*}
    Using induction on the coefficients of the series $F_r(m,k;z)$ and the definition of the Shimura correspondence, one can prove that
    \begin{align*}
        F_r(m,k;z) \ | \ T(\ell^2) \equiv 0 \pmod{m}.
    \end{align*}
    Applying Theorem \ref{thm:r-F-to-a} with \eqref{T-l2}, for all positive integers $n$, we obtain
    \begin{align*}
        a_r(m,k,n\ell^2) &+ \chi\chi_m^{k-1}(\ell)\left(\frac{(-1)^{\frac{r(m^2-m-1)-1}{2}}n}{\ell}\right) \ell^{\frac{r(m^2-m-2)-3}{2}}a_r(m,k,n) \\ &\qquad + \chi\chi_m^{k-1}(\ell^2)\ell^{r(m^2-m-2)-2}a_r(m,k,n/\ell^2) \equiv 0 \pmod{m}.
    \end{align*}
    Replacing $n$ by $n\ell$, where $\gcd(n,\ell)=1$ and using the fact that $\left(\frac{n\ell}{\ell}\right) = 0$, we get
    \begin{align*}
        a_r(m,k,n\ell^3) \equiv 0 \pmod{m}.
    \end{align*}
 The above congruence along with the definition of $F_r(m,k;z)$, completes the proof of \eqref{p2 r odd}.

    We now consider the case $r$ is even. We note that $F_r(m,k;z) \in  S_{\frac{r(m^2-m-1)}{2}}(\Gamma_0(576m),\chi_{-1}^\alpha \chi_m^{k-1})_m$ since $\chi^r = \chi_{0}$. Utilizing Proposition \ref{thm:serre} once again, one can conclude that the set $\mathfrak{P}(m)$ contains a positive proportion of all primes, where $\mathfrak{P}(m)$ denotes the collection of primes $\ell \equiv -1 \pmod{576m}$ having the property that $ f \ | \ T_\ell \equiv 0 \pmod{m} $
    for every $f \in S_{\frac{r(m^2-m-1)}{2}}(\Gamma_0(576m), \chi_{-1}^\alpha \chi_m^{k-1})_m$.  Let $\ell \in \mathfrak{P}(m)$. Then, using Theorem \ref{thm:r-F-to-a} and \eqref{T-l}, we arrive at
    \begin{align*}
        a_r(m,k,n\ell) + \chi_{-1}^\alpha\chi_m^{k-1}(\ell) \ell^{\frac{r(m^2-m-1)-2}{2}} a_r(m,k,n/\ell) \equiv 0 \pmod{m}.
    \end{align*}
   Finally, combining the above congruence along with the definition of $F_r(m,k;z)$ yields \eqref{p2 r even}.
\end{proof}
\begin{proof}[Proof of Theorem \ref{thm:r3k1}]
Taking $k=1$ in \eqref{eq:eta-delta}, we get
\begin{align*}
    \left(\frac{\eta^m(mz)}{\eta(z)}\right)^{\!r} \equiv \Delta^{r\delta(m,1)}(z) \pmod{m}.
\end{align*}
Similarly, we deduce 
\begin{align*}
    \left(\frac{\eta^m(z)}{\eta(mz)}\right)^{\!r} \equiv 1 \pmod{m}.
\end{align*}
\sloppy Using \cite[Theorem 1.64]{Ono1}, we observe that $\left(\frac{\eta^m(mz)}{\eta(z)}\right)^{\!r} \ | \ U(m)$ and $\left(\frac{\eta^m(z)}{\eta(mz)}\right)^{\!r}$ are modular forms of weight $\frac{r(m-1)}{2}$ over $\Gamma_0(m)$, hence their product is of weight $r(m-1)$. Using Mathematica, we computed Fourier coefficients of $\Delta^{r\delta(m,1)}(z) \ | \ U(m) \Mod{m}$ up to an appropriate number of terms and then expressed it as a linear combination of basis elements of the space of cusp forms of weight $r(m-1)$ as follows: 
\begin{align*}
    \Delta^{r\delta(m,1)}(z) \ | \ U(m) \equiv
    \begin{cases}
        \sum_{j \geq 0} \alpha_j \Delta(z)^j E_4(z)^{\frac{r(m-1)}{4}-3j} \Mod{m}, \ \text{if } 4 \ | \ r(m-1), \\
        \sum_{j \geq 0} \alpha_j \Delta(z)^j E_6(z) E_4(z)^{\frac{r(m-1)-6}{4}-3j} \Mod{m}, \ \text{if } 4 \nmid r(m-1),
    \end{cases}
\end{align*}
where $\alpha_j \in \mathbb{F}_m$ are obtained by comparing coefficients. Applying Sturm's theorem \cite{Sturm} on the product of $\left(\frac{\eta^m(mz)}{\eta(z)}\right)^{\!r} \ | \ U(m)$ and $\left(\frac{\eta^m(z)}{\eta(mz)}\right)^{\!r}$, after a finite computation, one verifies the above congruence. If the resulting expression vanishes modulo $m$, then a Ramanujan-type congruence is expected (see \cite{Boylan,KL}). Otherwise, we use the above congruence and Theorem \ref{thm:r-F-to-a} to express $F_r(m,1;z) \Mod{m}$ in terms of $E_4(24z), E_6(24z)$ and $\eta(24z)$, naming it $G_r(m,1;z)$. It can be shown that
\begin{align*}
    F_r(m,1;z) \ | \ T &\equiv G_r(m,1;z) \ | \ T \pmod{m},
\end{align*}
where the operator $T \coloneqq T(\ell^2)$ or $T_\ell$, depending on the parity of $r$, is applied according to weight and character. Using Sturm's theorem again, one verifies that for some $\ell$ (we checked for prime $\ell$ with $5 \leq \ell \leq 59$, except for $r=1$, $m=19$)
\begin{align*}
    G_r(m,1;z) \ | \ T \equiv 0 \pmod{m}.
\end{align*}
The result follows using arguments similar to the proof of Theorem \ref{main-r}.
We consider the case $r=3$ and $m=13$ as an example. Using Strum's theorem and with the help of Mathematica, we derived
\begin{align*}
    \Delta^{21}(z) \ | \ U(13) \equiv  4E_4^3(z) \Delta^2(z) + 6\Delta^3(z) \pmod{13}.
\end{align*}
Using Theorem \ref{thm:r-F-to-a}, we obtain
\begin{align*}
    F_3(13,1;z) \equiv 4E_4^3(24z)\eta^9(24z) + 6\eta^{33}(24z) \pmod{13}.
\end{align*}
By Sturm's theorem, it can be verified with a finite computation that
\begin{align*}
    4E_4^3(24z)\eta^9(24z) + 6\eta^{33}(24z) \ | \ T(11^2) \equiv 0 \pmod{13},
\end{align*}
which yields
\begin{align}
    p_3\left(\frac{13\cdot 11^3 n + 3}{24}\right) \equiv 0 \pmod{13} \label{eq: 3-11-13}
\end{align}
for all non-negative integers $n$ coprime to $11$. Similarly, for $r=3$ and $m=19$, we obtained
\begin{align*}
    \Delta^{45}(z) \ | \ U(19) \equiv 2 E_4^3(z) E_6(z) \Delta^3(z) + 5 E_6(z) \Delta^4(z) \pmod{19}.
\end{align*}
Using Sturm's theorem and Theorem \ref{thm:r-F-to-a}, it can be verified that \eqref{p2 r odd} holds for $(k,r,m,\ell) = (1,3,19,5)$.
\end{proof}

\begin{proof}[Proof of Theorem \ref{thm:Newmann}]
Using Theorem \ref{thm:r-F-modform}, we have
\begin{align*}
F_r(m,1;z)= \sum_{\substack{n \geq 0 \\ m n \equiv -r \Mod{24}}} p_r\left(\frac{mn + r}{24}\right) q^n\in S_{\frac{r(m^2-m-1)}{2}}(\Gamma_0(576m),\chi^r \chi_{-1}^\alpha)_m.
\end{align*}
Since $m$ is $r$-good prime, for each $0\leq v\leq m-1$, let $n_v$ be a fixed nonnegative integer for which $mn_v\equiv -r\pmod{24}$ and
\begin{align}
p_r\left(\frac{mn_v + r}{24}\right)\equiv v\pmod{m}. \label{p_r(v)}
\end{align}
Let $\mathcal{M}_m$ be the set of primes $p$ such that $p \ | \ n_v$ for some $v$ and set
\begin{align*}
\mathcal{P}_m:=\prod_{p|\mathcal{M}_m}p. 
\end{align*}
It follows that
$F_r(m,1;z)\in S_{\frac{r(m^2-m-1)}{2}}(\Gamma_0(576m\mathcal{P}_m),\chi^r \chi_{-1}^\alpha )_m.$

\noindent
\textbf{Case-I:} Suppose $r$ is odd.
By Theorem \ref{thm:serre} and the commutativity of the Shimura correspondence, a positive proportion of the primes $\ell\equiv -1\pmod{576m\mathcal{P}_m}$ have the property that
\begin{align*}
F_r(m,1;z) \ | \ T(\ell^2)\equiv 0\pmod{m}. 
\end{align*}
Using \eqref{T-l2} in the above congruence, we get
\begin{align*}
p_r\left(\frac{mn_v\ell^2 + r}{24}\right)+\chi^r(\ell)\left(\frac{(-1)^{\frac{r(m^2-m-1)-1}{2}}n_v}{\ell} \right)&\ell^{\frac{r(m^2-m-1)-3}{2}}p_r\left(\frac{mn_v + r}{24}\right) \\
&\quad\equiv 0\pmod{m}. 
\end{align*}
If $n_v=\prod_{i}p_i$ then $\left(\frac{n_v}{\ell}\right)=\prod_i\left(\frac{p_i}{\ell}\right)$. Since $r$ is odd, $n_v$ is odd. Since $\ell\equiv -1\pmod{576m\mathcal{P}_m}$, we have $\ell\equiv -1\pmod{p_i}$ and $\ell\equiv 3\pmod{4}$. By quadratic reciprocity law, we find that $\left(\frac{p_i}{\ell}\right)=\left(\frac{\ell}{p_i}\right)\left(\frac{-1}{p_i}\right)=\left(\frac{1}{p_i}\right)=1.$
Thus, in view of \eqref{p_r(v)}, we obtain
\begin{align}
  p_r\left(\frac{mn_v\ell^2 + r}{24}\right)\equiv -\chi(\ell)\left(\frac{(-1)^{\frac{r(m^2-m-1)-1}{2}}}{\ell} \right)(-1)^{\frac{r(m^2-m-1)-3}{2}} v\equiv v\pmod{m}. \label{r-1}
\end{align}
Employing Proposition \ref{thm:serre} and the prime number theorem, we find that the number of integers $\ell<X$ satisfying \eqref{r-1} is $\gg X/\log X$. This gives the estimate $\sqrt{X}/\log X$ for $v \neq 0$. If $v=0$, then applying Theorem \ref{main-r}, we obtain the desired result.

\noindent
\sloppy \textbf{Case-II:} Suppose $r$ is even. Employing Theorem \ref{thm:serre}, a positive proportion of the primes $\ell\equiv -1\pmod{576m\mathcal{P}_m}$ have the property that
\begin{align*}
F_r(m,1;z) \ | \ T_\ell\equiv 0\pmod{m}. 
\end{align*}
Using \eqref{T-l},  for $n=n_v\ell$ with $\gcd(n_v,\ell)=1$, we have
\begin{align*}
p_r\left(\frac{mn_v\ell^2 + r}{24}\right)+\chi_{-1}^{\alpha}(\ell)\ell^{\frac{r(m^2-m-1)}{2}-1} p_r\left(\frac{mn_v + r}{24}\right)\equiv  0\pmod{m}. 
\end{align*}
Therefore, using \eqref{p_r(v)}, one obtains
\begin{align*}
p_r\left(\frac{mn_v\ell^2 + r}{24}\right)+\chi_{-1}^{\alpha}(\ell)v\ell^{\frac{r(m^2-m-1)}{2}-1} \equiv  0\pmod{m}. 
\end{align*}
 Since $\ell\equiv -1\pmod{m}$, we arrive at
\begin{align*}
p_r\left(\frac{mn_v\ell^2 + r}{24}\right)\equiv v\pmod{m}.
\end{align*}
Utilizing the prime number theorem, Proposition \ref{thm:serre} and Theorem \ref{main-r}, we complete the proof of Theorem \ref{thm:Newmann}.
\end{proof}

{\bf Acknowledgments:} The first author is a post-doctoral fellow  supported by the Core
Research Grant (Grant No. CRG/2023/002122). The second author is grateful for the support from the Anusandhan National Research Foundation (ANRF), India, through the
ARG-MATRICS Grant (Grant No. ANRF/ARGM/2025/002002/MTR) and the Core
Research Grant (Grant No. CRG/2023/002122). The last author's research is supported by the CSIR, Government of India (File No. 09/1022(20942)/2025-EMR-I). The authors thank IIT Indore for providing a conductive research environment.

{\bf Conflict of Interest:}
The authors declare that they have no conflict of interest.


{\bf AI declaration:} The authors declare that they have not used any AI tools to obtain the results of this paper. However, they used Mathematica software to obtain the tables mentioned in Theorem \ref{thm:r3k1}.  

\bibliographystyle{plain}
\bibliography{reference}
\end{document}